\documentclass[12pt,a4paper]{amsart}
\usepackage[T1]{fontenc}
\usepackage{lmodern,amsmath,amssymb,indentfirst}
\usepackage[a4paper,textwidth=16cm,textheight=24cm,
top=2.85cm,hcentering]{geometry}
\usepackage[expansion=false]{microtype}
\usepackage[colorlinks=true,linkcolor=blue,citecolor=blue,urlcolor=blue,pagebackref=true,bookmarksopen=true,bookmarksnumbered=true]{hyperref}

\renewcommand*{\backrefalt}[4]{%
  \ifnum#1>0\relax\unskip\nobreak\hspace{.25em}\mbox{\normalfont\footnotesize #2}\fi}
\hypersetup{
  pdftitle={The Busemann-Petty problem for quermassintegrals},
  pdfsubject={Convex geometry. 2020 Mathematics Subject Classification 52A20, 52A38, 52A40},
  pdfkeywords={Busemann-Petty problem, quermassintegrals, central sections, surface area, first variation}}

\allowdisplaybreaks[4]
\numberwithin{equation}{section}
\newtheorem{theorem}{Theorem}[section]
\newtheorem{corollary}[theorem]{Corollary}
\newtheorem{lemma}[theorem]{Lemma}
\newcommand{\R}{\mathbb R}
\newcommand{\dd}{\,\mathrm{d}}
\newcommand{\av}[1]{\langle #1\rangle_E}
\newcommand{\K}{\mathcal{K}_{os}^n}
\theoremstyle{definition}
\newtheorem{question}{Question}
\makeatletter
\let\amsadminnotes\@adminfootnotes
\renewcommand{\@adminfootnotes}{%
  \begingroup\let\@subjclass\@empty\let\@keywords\@empty
  \amsadminnotes\endgroup}
\renewcommand{\@settitle}{%
  \global\topskip\normaltopskip
  {\centering\Large\bfseries\@title\par}}
\renewcommand{\@setabstracta}{%
  \ifvoid\abstractbox\else
    \vskip 14pt\box\abstractbox\prevdepth\z@
  \fi}
\renewenvironment{abstract}{%
  \global\setbox\abstractbox=\vtop\bgroup
  \normalfont\normalsize
  \list{}{\leftmargin28pt\rightmargin\leftmargin
    \labelwidth\z@\labelsep\z@\itemindent\z@\listparindent\z@
    \topsep\z@\partopsep\z@\parsep\z@}%
  \item[]\textbf{Abstract.}\enspace\ignorespaces
}{%
  \par\smallskip\noindent\textbf{2020 Mathematics Subject Classification.}\enspace
  \@subjclass\@addpunct.
  \par\smallskip\raggedright\noindent\textbf{Keywords.}\enspace
  \@keywords\@addpunct.
  \endlist\egroup}
\renewcommand{\section}{%
  \@startsection{section}{1}{\z@}%
  {\linespacing\@plus.4\linespacing\@minus.2\linespacing}%
  {.7\linespacing}{\normalfont\centering\bfseries}}
\renewcommand{\@bibtitlestyle}{\specialsection*{\scshape\refname}}
\makeatother

\makeatletter
\renewcommand{\@setauthors}{%
  \begingroup
    \centering\normalfont\medskip
    \normalsize\authors\par
    \smallskip\small
    \def\address##1##2{##2\par}%
    \addresses
  \endgroup}
\renewcommand{\@setaddresses}{}
\makeatother

\title{On the Busemann--Petty problem for quermassintegrals}

\author{Jiangyan Tao}
\address{School of Mathematical Sciences, Zhejiang Normal University, Zhejiang, 321004, China}

\thanks{E-mail address: taojiangyan@zjnu.edu.cn.}


\begin{document}

\begin{abstract}
Let \(K\) and \(L\) be origin-symmetric convex bodies in
\(\R^n\). The Busemann--Petty problem for quermassintegrals
asks whether the \(i\)th quermassintegral of \(K\) is no
greater than that of \(L\) whenever the same inequality
holds for all their corresponding \(k\)-dimensional central
sections. We give a negative answer for every \(1\le i<k<n\).
In fact, for fixed \(n\) and \(i\), the same pair of convex
bodies gives a counterexample for all admissible section
dimensions. In particular, the Busemann--Petty problem for
surface area has a negative answer in every dimension
\(n\ge3\). Together with the known results for volume, this
gives a complete solution of the problem for \(0\le i<k<n\),
with an affirmative answer precisely when \(i=0\) and
\(k\le3\).
\end{abstract}
\maketitle
\thispagestyle{plain}
\vspace{-8pt}

\section{Introduction}

Let \(\mathcal{K}_{os}^n\) denote the class of all origin-symmetric
convex bodies in \(\R^n\), that is, compact convex sets \(K\subset\R^n\)
with nonempty interior satisfying \(K=-K\). For \(1\le k\le n\),
let \(G_{n,k}\) denote the set of all \(k\)-dimensional linear
subspaces of \(\R^n\). We write \(|K|\) and \(W_i(K)\) for the
volume and the \(i\)th quermassintegral of \(K\), respectively.
For \(E\in G_{n,k}\), both \(|K\cap E|\) and \(W_i(K\cap E)\)
are computed in \(E\).

The classical Busemann--Petty problem~\cite{BP} asks whether, for
\(K,L\in\K\), the inequalities
\[
 |K\cap H|\le |L\cap H|
\]
for every \(H\in G_{n,n-1}\) imply the volume inequality
\[
 |K|\le |L|.
\]
The answer is affirmative for \(n\le4\) and negative for
\(n\ge5\) (see~\cite{G,GKS,Z4} and the references therein).

Zhang~\cite{Z} considered the corresponding problem for
\(k\)-dimensional central sections. For \(k=1\), the comparison of the lengths of the central sections implies \(K\subseteq L\). For \(4\le k<n\), Bourgain and Zhang~\cite{BZ} gave a
negative answer. Koldobsky~\cite{K} obtained the same result
by Fourier analysis, and Rubin and Zhang~\cite{RZ} extended
the problem to dual volumes of central sections. Recently, Lin, Liu and Xiong~\cite[Theorem~1.1]{LLX}
gave an affirmative answer in the remaining cases \(k=2,3\).
For other generalizations and variants of the Busemann--Petty
problem, see~\cite{Kg,KKZ,KYY,Y,Zv}.

Let \(M\) be a convex body in a \(k\)-dimensional Euclidean
space \(E\). The quermassintegrals \(W_i(M)\), \(0\le i\le k\),
are defined by the Steiner formula (see~\cite{Sch})
\begin{equation}\label{steiner}
	|M+tB_E|=\sum_{i=0}^k\binom{k}{i}W_i(M)t^i,
	\qquad t\ge0,
\end{equation}
where \(B_E\) denotes the Euclidean unit ball in \(E\).
In particular, \(W_0(M)=|M|\) and \(\mathrm{S}(M)=kW_1(M)\), where
\(\mathrm{S}(M)\) denotes the surface area of \(M\) in its ambient space.
Replacing volume by the \(i\)th quermassintegral
in the generalized Busemann--Petty problem leads to the
following question.

\begin{question}\label{qexact}
Let \(0\le i<k<n\) be integers and let \(K,L\in\K\). Assume that
\begin{equation}\label{comparison}
 W_i(K\cap E)\le W_i(L\cap E)
\end{equation}
for every \(E\in G_{n,k}\). Does it follow that
\begin{equation}\label{exactgoal}
 W_i(K)\le W_i(L)\,?
\end{equation}
\end{question}

For \(i=0\), Question~\ref{qexact} reduces to the generalized
Busemann--Petty problem, while for \(i=1\) and \(k=n-1\),
it reduces to the Busemann--Petty problem for surface area.
By comparing the unit cube with a Euclidean ball of suitable
radius, K\"onig and Koldobsky~\cite[Theorem~12]{KK} gave
a negative answer to the latter for \(n\ge14\).
For related slicing inequalities for quermassintegrals of sections,
see Brazitikos and Liakopoulos~\cite{BL} and Liakopoulos~\cite{L}.

We give a negative answer to Question~\ref{qexact} for every
\(1\le i<k<n\). In fact, we prove the following stronger result.

\begin{theorem}\label{main}
	Let \(n\ge3\) and \(1\le i\le n-2\). There exist
	\(K,L\in\mathcal{K}_{os}^n\) such that
	\begin{equation}\label{mainineq}
		W_i(K\cap E)<W_i(L\cap E)
	\end{equation}
	for every linear subspace \(E\) of \(\R^n\) with
	\(i<\dim E<n\), whereas
	\[
	W_i(K)>W_i(L).
	\]
\end{theorem}

Since \(\mathrm{S}(K)=nW_1(K)\) and \(\mathrm{S}(K\cap E)=kW_1(K\cap E)\)
for \(E\in G_{n,k}\), taking \(i=1\) in Theorem~\ref{main}
gives the following corollary.

\begin{corollary}\label{surface}
	For every \(n\ge3\), there exist \(K,L\in\mathcal{K}_{os}^n\)
	such that
	\[
	\mathrm{S}(K\cap E)<\mathrm{S}(L\cap E)
	\]
	for every \(E\in G_{n,k}\) and every \(2\le k<n\), whereas
	\(\mathrm{S}(K)>\mathrm{S}(L)\).
\end{corollary}

Combining Theorem~\ref{main} with the known results for
volume, we obtain a complete answer to Question~\ref{qexact}.

\begin{corollary}\label{complete}
	Let \(0\le i<k<n\). Question~\ref{qexact} has an affirmative
	answer if and only if \(i=0\) and \(k\le3\).
\end{corollary}

For fixed \(n\) and \(i\), Theorem~\ref{main} gives a single
pair of convex bodies satisfying~\eqref{mainineq} for all
section dimensions \(i<k<n\). Thus, even comparison of the
\(i\)th quermassintegrals of central sections in all admissible
dimensions does not imply the corresponding inequality in the ambient space. When \(k=i+1\), the
quantities in~\eqref{mainineq} are proportional to the mean
widths of the sections.

Corollary~\ref{surface} extends the negative result of
K\"onig and Koldobsky~\cite{KK} to all ambient dimensions
\(n\ge3\) and all section dimensions \(2\le k<n\).
Furthermore, Corollary~\ref{complete} shows that the
affirmative cases of the Busemann--Petty problem for
quermassintegrals occur only in the volume case.

To prove Theorem~\ref{main}, we seek \(M\in\mathcal{K}_{os}^n\)
and an even function \(f\) on \(\mathbb{S}^{n-1}\) such that the convex
bodies \(M_s\) with radial functions \(\rho_{M_s}=\rho_M e^{sf}\)
satisfy
\[
\frac{\mathrm{d}}{\mathrm{d}s}W_i(M_s\cap E)\Big|_{s=0}<0
\quad\text{and}\quad
\frac{\mathrm{d}}{\mathrm{d}s}W_i(M_s)\Big|_{s=0}>0
\]
for every linear subspace \(E\) with \(i<\dim E<n\).
If \(M\) is the Euclidean unit ball, rotation invariance
implies that the first inequality, averaged over \(G_{n,k}\),
contradicts the second one.

For \(i\ge1\), we use the dependence of the first variation
on the principal curvatures of the sections. Fix a unit
vector \(e\) and take
\[
\frac{1}{\rho_M(u)}
=1-\varepsilon t^2-\frac{\varepsilon}{m^2}\cos(mt),
\qquad t=\langle u,e\rangle.
\]
The last term and its first derivative tend uniformly to zero
as \(m\to\infty\), while its second derivative
\(\varepsilon\cos(mt)\) produces an oscillation in the principal
curvatures of the sections. By choosing a term of the same
frequency in \(f\), we cancel the terms of order \(\varepsilon\)
in the first variation as \(m\to\infty\). The dependence of
the terms of order \(\varepsilon^2\) on the section dimension
then allows us to obtain the desired inequalities. The main
difficulty is to make the estimates uniform in \(E\), since
\(\cos(mt)\) may vary slowly when \(E\) is nearly orthogonal
to \(e\).

The paper is organized as follows. In Section~\ref{prelim}, we
recall the integral representation of the quermassintegrals of
sections and establish the first variation formula. In
Section~\ref{construction}, we compute the principal curvatures
of the sections used in the construction, establish a uniform
convergence lemma, and then prove Theorem~\ref{main}.

\vskip 20pt
\section{Preliminaries}\label{prelim}

Let \(\langle\cdot,\cdot\rangle\) and \(|\cdot|\) denote the
Euclidean inner product and norm, respectively. For \(E\in
G_{n,k}\), we write \(P_E\) for the orthogonal projection onto
\(E\) and \(\mathbb{S}(E)\) for the unit sphere in \(E\).
We set \(\omega_k=|B_E|\) and
\(\mathbb{S}^{n-1}=\mathbb{S}(\R^n)\). We equip \(G_{n,k}\) with its rotation
invariant probability measure. For an integrable function \(f\) on \(\mathbb{S}(E)\),
we write
\[
 \av{f}=\frac{1}{k\omega_k}\int_{\mathbb{S}(E)} f(u)\dd u,
\]
where \(\mathrm{d}u\) denotes the usual surface area measure on \(\mathbb{S}(E)\).

Let \(M\) be a convex body in \(E\) containing the origin in
its interior. The support function \(h_M\) and the radial
function \(\rho_M\) of \(M\) are defined by
\[
 h_M(v)=\max_{x\in M}\langle x,v\rangle,\qquad
 \rho_M(u)=\max\{t\ge0:tu\in M\},
 \qquad v\in E,\quad u\in \mathbb{S}(E).
\]

For \(0\le j\le k-1\), let \(S_j^E(M,\cdot)\) denote the mixed
area measure in \(E\) of \(j\) copies of \(M\) and \(k-1-j\)
copies of \(B_E\). By the integral representation of mixed
volumes (see~\cite[Chapters~4 and~5]{Sch}),
\[
 W_i(M)=\frac1k\int_{\mathbb{S}(E)}h_M(v)\dd S_{k-1-i}^E(M,v),
 \qquad 0\le i<k.
\]
Since \(S_0^E(M,\cdot)\) is the surface area measure of \(B_E\),
\begin{equation}\label{width}
 W_{k-1}(M)=\frac1k\int_{\mathbb{S}(E)}h_M(u)\dd u
 =\frac{\omega_k}{2}\av{h_M(u)+h_M(-u)}.
\end{equation}
The last average is the mean width of \(M\).

For \(K\in\K\), \(E\in G_{n,k}\) and \(0\le i<k\), we thus have
\begin{equation}\label{sectionwi}
 W_i(K\cap E)=\frac1k\int_{\mathbb{S}(E)}h_{K\cap E}(v)
                 \dd S^E_{k-1-i}(K\cap E,v).
\end{equation}
For \(H=\xi^\perp\) with \(\xi\in \mathbb{S}^{n-1}\), formula~\eqref{sectionwi} becomes
\[
 W_i(K\cap H)=\frac1{n-1}\int_{\mathbb{S}(H)}
 h_{K\cap H}(v)\dd S^H_{n-2-i}(K\cap H,v).
\]
For \(u\in \mathbb{S}(H)\) and \(v\in H\), we have
\[
 \rho_{K\cap H}(u)=\rho_K(u),\qquad
 h_{K\cap H}(v)=\min_{t\in\R}h_K(v+t\xi).
\]
Indeed, the first equality follows from the definition of the
radial function. For the second one, consider \(\R^n\) endowed
with the norm whose unit ball is \(K\). The norm of the
functional \(x\mapsto\langle x,v\rangle\) on \(H\) is
\(h_{K\cap H}(v)\). Its extensions to \(\R^n\) have norms
\(h_K(v+t\xi)\), \(t\in\R\). The assertion follows from the
Hahn--Banach theorem. Notice that \(h_K|_H=h_{P_HK}\).

For \(i=0\), the polar coordinate formula gives
\[
 |K\cap E|=\frac1k\int_{\mathbb{S}(E)}\rho_K(u)^k\dd u.
\]
For \(1\le i<k\), one cannot write \(W_i(M)=\nu(M)\) for
all origin-symmetric convex bodies \(M\) in \(E\) with a fixed
locally finite Borel measure \(\nu\) on \(E\). Thus a direct
application of the Busemann--Petty problem for measures
(see~\cite{Zv}) by choosing such a measure is not possible.

Indeed, suppose that \(\nu\) is such a measure. Since
\(\nu(sB_E)=\omega_k s^{k-i}\) for \(s>0\), we have
\(\nu(\{0\})=0\). For \(v\in \mathbb{S}(E)\), let \(D_v=B_E\cap v^\perp\).
By continuity from above and Kubota's formula~\cite[Chapter~5]{Sch},
\[
 \nu(D_v)=\lim_{s\downarrow0} W_i(D_v+sB_E)
 =\frac{\omega_k}{\omega_{k-i}}\int_{G(E,k-i)}|P_FD_v|\dd F>0.
\]
Here \(G(E,j)\) denotes the set of all \(j\)-dimensional linear
subspaces of \(E\) equipped with the rotation invariant probability
measure. For almost every \(F\in G(E,k-i)\), we have
\(F\cap\R v=\{0\}\) since \(k-i\le k-1\). Hence \(P_FD_v\)
has nonempty interior in \(F\), which proves the strict inequality.
On the other hand, Fubini's theorem gives
\[
 \int_{\mathbb{S}(E)}\nu(D_v)\dd v
 =\int_{B_E}\int_{\mathbb{S}(E)}
   \mathbf1_{\{\langle x,v\rangle=0\}}\dd v\dd\nu(x)
 =k\omega_k\nu(\{0\})=0,
\]
a contradiction.

We next derive the variational formula used in the proof of
Theorem~\ref{main}. Let \(2\le k\le n\), \(E\in G_{n,k}\) and
let \(M\) be a convex body in \(E\) with positive radial function
\(\rho\in C^2(\mathbb{S}(E))\). Denote by \(\lambda_1,\ldots,\lambda_{k-1}\)
the principal curvatures of \(\partial M\) at \(\rho(u)u\), with
the convention that they are equal to one for \(B_E\). Set
\(H_0=1\) and
\[
 H_i(u)=\binom{k-1}{i}^{-1}
 \sum_{1\le j_1<\cdots<j_i\le k-1}
 \lambda_{j_1}\cdots\lambda_{j_i},\qquad 1\le i<k.
\]

\begin{lemma}\label{lemvariation}
Let \(f\in C^2(\mathbb{S}(E))\). Suppose that \(\rho_s=\rho e^{sf}\) is
the radial function of a convex body \(M_s\) in \(E\) for all
sufficiently small \(|s|\). Then, for \(0\le i<k\),
\begin{equation}\label{variation}
 \frac1{(k-i)\omega_k}\frac{\mathrm{d}}{\mathrm{d}s}W_i(M_s)\Big|_{s=0}
 =\av{f\rho^k H_i}.
\end{equation}
\end{lemma}

\begin{proof}
Let \(x=\rho(u)u\), and let \(\nu\) be the outer unit normal to
\(\partial M\) at \(x\). Since
\[
 \frac{\mathrm{d}}{\mathrm{d}s}\bigl(\rho_s(u)u\bigr)\Big|_{s=0}=f(u)x,
\]
the normal velocity at \(x\) is \(f(u)\langle x,\nu\rangle\).
By the first variation formula for quermassintegrals
(see, for example,~\cite[(2.1)]{SWX}),
\begin{equation}\label{normal}
 \frac{\mathrm{d}}{\mathrm{d}s}W_i(M_s)\Big|_{s=0}
 =\frac{k-i}{k}\int_{\partial M}
       f(u)\langle x,\nu\rangle H_i(u)\dd A(x),
\end{equation}
where \(\mathrm{d}A\) is the surface area element on \(\partial M\).

For completeness, the coefficient in~\eqref{normal} follows
directly from~\eqref{steiner}. The normal velocity of
\(\partial(M_s+tB_E)\) at \(x+t\nu\) is also
\(f(u)\langle x,\nu\rangle\), since the derivative of the unit
normal is orthogonal to \(\nu\). Hence
\begin{align*}
 \sum_{j=0}^k\binom{k}{j}t^j
 \frac{\mathrm{d}}{\mathrm{d}s} W_j(M_s)\Big|_{s=0}
 &=\int_{\partial M} f(u)\langle x,\nu\rangle
             \prod_{j=1}^{k-1}(1+t\lambda_j)\dd A(x)\\
 &=\sum_{j=0}^{k-1}\binom{k-1}{j}t^j
     \int_{\partial M} f(u)\langle x,\nu\rangle H_j(u)\dd A(x).
\end{align*}
Comparing coefficients of \(t^i\) gives~\eqref{normal}.
Now~\eqref{variation} follows from the identity
(see~\cite[Section~3]{GHWXY})
\[
 \langle x,\nu\rangle\dd A(x)=\rho(u)^k\dd u.
\]
This yields the desired result
\end{proof}

Now let \(\rho,f\in C^2(\mathbb{S}^{n-1})\) and suppose that
\(\rho e^{sf}\) is the radial function of a convex body \(M_s\)
in \(\R^n\) for all sufficiently small \(|s|\). Since \(\rho_{M_s\cap E}=\rho_{M_s}|_{\mathbb{S}(E)}\),
Lemma~\ref{lemvariation} gives
\begin{equation}\label{DE}
 D_E(f):=\frac1{(k-i)\omega_k}
 \frac{\mathrm{d}}{\mathrm{d}s}W_i(M_s\cap E)\Big|_{s=0}=\av{f\rho^kH_i},
\end{equation}
where \(H_i\) is computed on \(\partial(M_0\cap E)\) in \(E\).
In particular, if \(M_0\) is the unit ball in \(\R^n\), then
\begin{equation}\label{ball}
 \int_{G_{n,k}}D_E(f)\dd E=\int_{G_{n,k}}\av{f}\dd E
 =\langle f\rangle_{\R^n}=D_{\R^n}(f).
\end{equation}
The second equality follows from rotation invariance.

\vskip 20pt
\section{Proof of Theorem~\ref{main}}\label{construction}

We first compute the principal curvatures of the sections of
convex bodies whose radial functions depend only on one coordinate.
Fix \(e\in \mathbb{S}^{n-1}\). For \(2\le k\le n\), \(E\in G_{n,k}\) and \(u\in \mathbb{S}(E)\), set
\begin{equation}\label{axis}
 a=|P_Ee|,\qquad t=\langle u,e\rangle,\qquad \tau=a^2-t^2.
\end{equation}
In particular, \(|t|\le a\le1\) and \(\tau=|P_Ee-tu|^2\).

\begin{lemma}\label{curvatures}
Let \(p\) be an even, positive, twice continuously differentiable
function on \([-1,1]\). If
\begin{equation}\label{convex}
 p-tp'>0,\qquad p-tp'+(1-t^2)p''>0
\end{equation}
on \([-1,1]\), then \(1/p(\langle u,e\rangle)\) is the radial function of
a body \(M\in\K\). The principal curvatures of
\(M\cap E\) at \(u/p(t)\) are
\begin{equation}\label{curv}
 \lambda=\frac{p-tp'}{\sqrt{1+\tau(p'/p)^2}},\qquad
 \mu=\frac{p-tp'+\tau p''}{\bigl(1+\tau(p'/p)^2\bigr)^{3/2}},
\end{equation}
with multiplicities \(k-2\) and \(1\), respectively. For \(1\le i<k\),
\begin{equation}\label{mean}
 H_i=\lambda^{i-1}\Big(\lambda+\frac{i}{k-1}(\mu-\lambda)\Big).
\end{equation}
\end{lemma}

\begin{proof}
On \(E\) consider the function
\[
 g(x)=|x|p\Bigl(\frac{\langle x,e\rangle}{|x|}\Bigr)\quad (x\ne0),\qquad g(0)=0.
\]
Write \(z=P_E e-tu\), so that \(\langle z,u\rangle=0\) and \(|z|^2=\tau\).
If \(v\in E\) and \(\langle v,u\rangle=0\), then
\[
 g(u+rv)=\sqrt{1+r^2|v|^2}\,
 p\biggl(\frac{t+r\,\langle v,z\rangle}{\sqrt{1+r^2|v|^2}}\biggr).
\]
Differentiating at \(r=0\) and using the homogeneity of \(g\), we get
\begin{equation}\label{hessian}
 \nabla g(u)=pu+p'z,\qquad
 \nabla^2g(u)[v,v]=(p-tp')|v|^2+p''\langle v,z\rangle^2.
\end{equation}
Moreover, \(\nabla^2 g(u)u=0\).

For \(E=\R^n\), we have \(|z|^2=1-t^2\). On \(u^\perp\) the
eigenvalues in~\eqref{hessian} are the two quantities in
\eqref{convex}. Thus \(g\) is convex on every line missing the
origin. On a line through the origin, \(g(ru)=|r|p(t)\) is convex
as well. Since \(g\) is even, the body \(M=\{x:g(x)\le1\}\)
belongs to \(\K\) and has the required radial function.

For an arbitrary \(E\in G_{n,k}\), the homogeneity of \(g\)
gives
\[
 \nabla g(x)=\nabla g(u),\qquad \nabla^2g(x)=p(t)\nabla^2g(u),
 \qquad x=u/p(t).
\]
Every tangent vector to \(g=1\) at \(x\) has the form
\[
 w=v-\frac{p'}{p}\langle v,z\rangle u,\qquad v\in E,\quad \langle v,u\rangle=0.
\]
Since \(\nu=\nabla g/|\nabla g|\), the two fundamental forms are
\begin{align*}
 |w|^2&=|v|^2+(p'/p)^2\langle v,z\rangle^2,\\
 \langle w,\partial_w\nu\rangle
 &=\frac{\nabla^2g(x)[w,w]}{|\nabla g(x)|}
 =\frac{(p-tp')|v|^2+p''\langle v,z\rangle^2}{\sqrt{1+\tau(p'/p)^2}}.
\end{align*}
For \(z\ne0\), these forms are diagonal in an orthonormal basis
of \(u^\perp\cap E\) containing \(z/|z|\). Their quotient
\(\langle w,\partial_w\nu\rangle/|w|^2\) gives \(\lambda\) for \(v\perp z\)
and \(\mu\) for \(v\) parallel to \(z\), as in~\eqref{curv}.
If \(z=0\), then \(\tau=0\) and both values are \(p-tp'\).
Since \(\mu\) occurs in \(\binom{k-2}{i-1}\) of the
\(\binom{k-1}{i}\) products in \(H_i\), we have
\[
 H_i=\lambda^i+\frac{\binom{k-2}{i-1}}{\binom{k-1}{i}}
             \lambda^{i-1}(\mu-\lambda)
 =\lambda^{i-1}\Bigl(\lambda+\frac{i}{k-1}(\mu-\lambda)\Bigr).
\]
This completes the proof.
\end{proof}

To evaluate the first variation using Lemma~\ref{curvatures},
we shall need the following integration formulas. For \(a>0\),
choose the first axis in \(E\) along \(P_Ee\).
If \(x\) is the first coordinate of \(u\in \mathbb{S}(E)\), then \(t=ax\).
Integration with respect to this coordinate gives
\begin{equation}\label{coordinate}
 \av{F(a,t)}=c_k\int_{-1}^1 F(a,ax)(1-x^2)^{(k-3)/2}\dd x,
\end{equation}
where \(c_k\) normalizes the integral to one for \(F=1\).
For \(a=0\) both sides equal \(F(0,0)\). For each integer \(j\ge0\),
integrating the derivative of \(x^{2j+1}(1-x^2)^{(k-1)/2}\)
over \([-1,1]\) gives
\begin{equation}\label{moments}
 (2j+1)\av{\tau t^{2j}}=(k-1)\av{t^{2j+2}}.
\end{equation}
Since \(\tau=a^2-t^2\), it follows that
\begin{equation}\label{six}
 \av{t^{2j+2}}=\frac{(2j+1)a^2}{k+2j}\av{t^{2j}},
 \qquad \av{t^6}=\frac{15a^6}{k(k+2)(k+4)}.
\end{equation}

The following lemma allows us to evaluate the limits of the
oscillatory integrals uniformly in \(E\), including the case
where \(a\) is close to zero.

\begin{lemma}\label{average}
Let \(F\) be continuous on \(\{(a,t):|t|\le a\le1\}\) and
suppose that \(F(0,0)=0\). As \(m\to\infty\),
\[
 \av{F(a,t)\cos(mt)}\longrightarrow0,\qquad
 \av{F(a,t)\cos^2(mt)}-\tfrac{1}{2}\av{F(a,t)}\longrightarrow0
\]
uniformly for \(E\in G_{n,k}\), \(2\le k\le n\).
\end{lemma}

\begin{proof}
Fix \(k\). Suppose that the first limit is not uniform in \(E\). By compactness,
there exist \(m_j\to\infty\) and \(a_j\to a\in[0,1]\) for which the absolute values of the averages are bounded
away from zero. For \(a=0\) this contradicts
\(\max_{|t|\le a_j}|F(a_j,t)|\to0\). For \(a>0\), uniform continuity
gives \(F(a_j,a_jx)=F(a,ax)+o(1)\) uniformly in \(x\). Hence
\eqref{coordinate} gives the averages as
\[
 c_k\int_{-1}^1 F(a,ax)(1-x^2)^{(k-3)/2}
                  \cos(m_j a_j x)\dd x+o(1).
\]
The integral tends to zero by the Riemann--Lebesgue lemma since
\(m_j a_j\to\infty\) and the weight is integrable even for \(k=2\).
This proves the first limit. The second follows from
\(2\cos^2(mt)=1+\cos(2mt)\). There are only finitely many
dimensions \(k\) for a given \(n\), so the limits are uniform
in \(k\) as well.
\end{proof}

With these preparations, we construct the required convex bodies.
Fix \(1\le i\le n-2\). In the proof below, \(i<k\le n\),
\(E\in G_{n,k}\), and \(a,t,\tau\) are given by~\eqref{axis}.
For \(k=n\), we have \(E=\R^n\), \(a=1\).
All the estimates below are uniform in \(k\) and \(E\) for
fixed \(n\) and \(i\).

\begin{proof}[Proof of Theorem~\ref{main}]
\textbf{Step~1.} We construct a convex body \(M\) and compute
\(D_E(f)\) at \(M\). For \(0<\varepsilon<1/10\) and a positive
integer \(m\), let
\begin{equation}\label{choice}
 p(t)=1-\varepsilon t^2,\qquad
 p_m(t)=p(t)-\frac{\varepsilon}{m^2}\cos(mt).
\end{equation}
Since
\[
 p_m'(t)=-2\varepsilon t+\frac{\varepsilon}{m}\sin(mt),
 \qquad
 p_m''(t)=-2\varepsilon+\varepsilon\cos(mt),
\]
we have, for \(-1\le t\le1\),
\begin{align*}
 p_m(t)&\ge1-2\varepsilon,\qquad
 p_m(t)-tp_m'(t)\ge1-2\varepsilon,\\
 p_m(t)-tp_m'(t)+(1-t^2)p_m''(t)&\ge1-5\varepsilon>0.
\end{align*}
By Lemma~\ref{curvatures}, there exists \(M\in\K\) with
\(\rho_M(u)=1/p_m(t)\). For every even \(f\in C^2[-1,1]\),
the function \(p_m e^{-sf}\) satisfies~\eqref{convex} for all
sufficiently small \(|s|\). Applying Lemma~\ref{curvatures}
again, we obtain \(M_s\in\K\) with
\(\rho_{M_s}(u)=\rho_M(u)e^{sf(t)}\).

Let \(\lambda,\mu\) be given by~\eqref{curv} with \(p\) as
in~\eqref{choice}. Since
\[
 p_m=p+O(m^{-2}),\quad p_m'=p'+O(m^{-1}),\quad
 p_m''=p''+\varepsilon\cos(mt),
\]
it follows from~\eqref{curv} and~\eqref{mean} that, on
\(\partial(M\cap E)\),
\begin{equation}\label{split}
 \begin{aligned}
 \rho_M^k H_i
 &=\frac{\lambda^{i-1}}{p^k}
   \Bigl(\lambda+\frac{i}{k-1}(\mu-\lambda)\Bigr)\\
 &\quad+\frac{i\varepsilon}{k-1}
   \frac{\tau\lambda^{i-1}\cos(mt)}
        {p^k\bigl(1+\tau(p'/p)^2\bigr)^{3/2}}+O(m^{-1}).
 \end{aligned}
\end{equation}
Here and below we first let \(m\to\infty\) for fixed
\(\varepsilon\) and then let \(\varepsilon\to0\). All the
denominators in~\eqref{split} are bounded away from zero for
\(|t|\le a\le1\) and \(0\le\varepsilon\le1/10\).

\textbf{Step~2.} We claim that
\begin{align}
 \lim_{m\to\infty}D_E(t^4)
 &=\av{t^4}+\varepsilon\Bigl(k+\frac{3i}{5}\Bigr)\av{t^6}
             +O(\varepsilon^2),\label{fourth}\\
 \lim_{m\to\infty}D_E\bigl(t^2\cos(mt)\bigr)
 &=\frac{i\varepsilon}{6}\av{t^4}
   +\frac{i(k+i-1)\varepsilon^2}{10}\av{t^6}
             +O(\varepsilon^3).\label{cosine}
\end{align}
Indeed, for a fixed even function \(g\in C^2[-1,1]\), multiplying
\eqref{split} by \(g(t)\) and integrating over \(\mathbb{S}(E)\), we obtain
from~\eqref{DE} and Lemma~\ref{average} that
\[
 \lim_{m\to\infty}D_E(g)
 =\biggl\langle g\frac{\lambda^{i-1}}{p^k}
      \Bigl(\lambda+\frac{i}{k-1}(\mu-\lambda)\Bigr)
   \biggr\rangle_E .
\]
Here we used the fact that \(\tau=0\) when \(a=t=0\).
Since \(p-tp'=1+\varepsilon t^2\) and \(p''=-2\varepsilon\),
\[
 p^{-k}=1+k\varepsilon t^2+O(\varepsilon^2),\quad
 \lambda=1+\varepsilon t^2+O(\varepsilon^2),\quad
 \mu-\lambda=-2\varepsilon\tau+O(\varepsilon^2).
\]
Consequently,
\begin{equation}\label{fixed}
 \lim_{m\to\infty}D_E(g)=\av{g}
 +\varepsilon\Bigl((k+i)\av{gt^2}
                 -\frac{2i}{k-1}\av{g\tau}\Bigr)
 +O(\varepsilon^2).
\end{equation}
Taking \(g(t)=t^4\) and using~\eqref{moments}, we get
\[
 (k+i)\av{t^6}-\frac{2i}{k-1}\av{\tau t^4}
 =\Bigl(k+i-\frac{2i}{5}\Bigr)\av{t^6},
\]
which proves~\eqref{fourth}.

Multiplying~\eqref{split} by \(t^2\cos(mt)\) instead, we obtain
two terms containing \(\cos(mt)\) and \(\cos^2(mt)\), respectively.
Since both coefficients vanish at \(a=t=0\), Lemma~\ref{average}
gives
\begin{align*}
 \lim_{m\to\infty}D_E\bigl(t^2\cos(mt)\bigr)
 &=\frac{i\varepsilon}{2(k-1)}
  \biggl\langle
   \frac{\tau t^2\lambda^{i-1}}{p^k\bigl(1+\tau(p'/p)^2\bigr)^{3/2}}
  \biggr\rangle_E\\
 &=\frac{i\varepsilon}{2(k-1)}
 \bigl(\av{\tau t^2}+(k+i-1)\varepsilon\av{\tau t^4}\bigr)
 +O(\varepsilon^3).
\end{align*}
By~\eqref{moments},
\[
 \av{\tau t^2}=\frac{k-1}{3}\av{t^4},\qquad
 \av{\tau t^4}=\frac{k-1}{5}\av{t^6}.
\]
Substituting these identities into the preceding equality
yields~\eqref{cosine}.

\textbf{Step~3.} We choose \(f\) so that \(D_E(f)<0\) for
every \(i<k<n\) and \(D_{\R^n}(f)>0\). By~\eqref{fourth}
and~\eqref{cosine},
\begin{align*}
 \lim_{m\to\infty}D_E\Bigl(\varepsilon t^4-\frac{6}{i}t^2\cos(mt)\Bigr)
 &=\varepsilon^2
 \Bigl(k+\frac{3i}{5}-\frac35(k+i-1)\Bigr)\av{t^6}
 +O(\varepsilon^3)\\
 &=\frac{2k+3}{5}\varepsilon^2\av{t^6}+O(\varepsilon^3).
\end{align*}
For \(k\le n-1\), we have \(2k+3\le2n+1\). For \(k=n\),
\eqref{six} gives \(\langle t^6\rangle_{\R^n}=15/(n(n+2)(n+4))\).
Set
\[
 \delta=\frac15\langle t^6\rangle_{\R^n}
 =\frac{3}{n(n+2)(n+4)}
\]
and take
\[
 f(t)=\varepsilon t^4-\frac6i t^2\cos(mt)
      -\varepsilon^2\Bigl(\frac{2n+1}{5}t^6+\delta\Bigr).
\]
Applying~\eqref{fixed} to \(g(t)=t^6\) and \(g(t)=1\), we have
\begin{equation}\label{separation}
 \lim_{m\to\infty}D_E(f)
 =\varepsilon^2\Bigl(\frac{2(k-n+1)}5\av{t^6}-\delta\Bigr)
       +O(\varepsilon^3).
\end{equation}
The expression in parentheses is at most \(-\delta\) for \(k<n\)
and is equal to \(\delta\) for \(k=n\). In particular, the
inequality is strict also when \(E\subset e^\perp\).

Choose \(\varepsilon>0\) so small that the remainder
in~\eqref{separation} is at most \(\delta\varepsilon^2/4\) in
absolute value. Fixing this \(\varepsilon\) and using the uniform
convergence in Lemma~\ref{average}, we can choose \(m\) sufficiently
large so that
\[
 D_E(f)\le-\frac{\delta\varepsilon^2}{2}\quad(i<k<n),
 \qquad D_{\R^n}(f)\ge\frac{\delta\varepsilon^2}{2}.
\]
\par
For these fixed \(\varepsilon\) and \(m\), we apply~\eqref{DE} at
\(M_s\) and obtain
\[
 \frac{1}{(k-i)\omega_k}\frac{\mathrm{d}}{\mathrm{d}s}W_i(M_s\cap E)
 =\av{f\rho_{M_s}^kH_i},
\]
where \(H_i\) is computed on \(\partial(M_s\cap E)\). In an
orthonormal frame of \(E\), the integrand is continuous in \(s\),
the frame and the point of the sphere. Thus the derivative is
continuous in \((s,E)\). By compactness of \(G_{n,k}\)
and since there are only finitely many \(k\), there exists
\(s_0>0\) such that these derivatives retain their signs for
\(0\le s\le s_0\). Hence
\[
 W_i(M_{s_0}\cap E)<W_i(M\cap E)
\]
for every \(E\) with \(i<\dim E<n\), whereas
\(W_i(M_{s_0})>W_i(M)\). Taking \(K=M_{s_0}\) and \(L=M\)
completes the proof.
\end{proof}

\noindent\textbf{Declaration on the use of AI.}
During the preparation of this work, the author used  OpenAI to assist with mathematical investigations, including the development of proofs, as well as literature searches and proofreading. The author subsequently reviewed, verified, and edited the content and takes full responsibility for
the content of the published article.

\vskip 20pt
\hypersetup{urlcolor=black}

\end{document}